\documentclass[11pt,reqno]{article}

\usepackage[T1]{fontenc}
\usepackage[utf8]{inputenc}
\usepackage[margin=1in]{geometry}
\usepackage{amsmath,amssymb,amsthm,mathtools}
\usepackage{booktabs}
\usepackage{array}
\usepackage{aliascnt}
\usepackage{enumitem}
\usepackage{xcolor}
\usepackage[expansion=false]{microtype}
\usepackage[colorlinks=true,linkcolor=blue!55!black,citecolor=blue!55!black,urlcolor=blue!55!black]{hyperref}
\usepackage[nameinlink,capitalise]{cleveref}

\theoremstyle{plain}
\newtheorem{theorem}{Theorem}[section]

\newaliascnt{proposition}{theorem}
\newtheorem{proposition}[proposition]{Proposition}
\aliascntresetthe{proposition}
\newaliascnt{lemma}{theorem}
\newtheorem{lemma}[lemma]{Lemma}
\aliascntresetthe{lemma}
\newaliascnt{corollary}{theorem}
\newtheorem{corollary}[corollary]{Corollary}
\aliascntresetthe{corollary}

\theoremstyle{definition}
\newaliascnt{definition}{theorem}
\newtheorem{definition}[definition]{Definition}
\aliascntresetthe{definition}
\newaliascnt{example}{theorem}
\newtheorem{example}[example]{Example}
\aliascntresetthe{example}
\newaliascnt{remark}{theorem}
\newtheorem{remark}[remark]{Remark}
\aliascntresetthe{remark}
\newaliascnt{problem}{theorem}
\newtheorem{problem}[problem]{Problem}
\aliascntresetthe{problem}
\newaliascnt{question}{theorem}
\newtheorem{question}[question]{Question}
\aliascntresetthe{question}

\crefname{theorem}{theorem}{theorems}
\Crefname{theorem}{Theorem}{Theorems}
\crefname{proposition}{proposition}{propositions}
\Crefname{proposition}{Proposition}{Propositions}
\crefname{lemma}{lemma}{lemmas}
\Crefname{lemma}{Lemma}{Lemmas}
\crefname{corollary}{corollary}{corollaries}
\Crefname{corollary}{Corollary}{Corollaries}
\crefname{definition}{definition}{definitions}
\Crefname{definition}{Definition}{Definitions}
\crefname{example}{example}{examples}
\Crefname{example}{Example}{Examples}
\crefname{remark}{remark}{remarks}
\Crefname{remark}{Remark}{Remarks}
\crefname{problem}{problem}{problems}
\Crefname{problem}{Problem}{Problems}
\crefname{question}{question}{questions}
\Crefname{question}{Question}{Questions}

\newcommand{\Cay}{\operatorname{Cay}}
\newcommand{\Bal}{\operatorname{Bal}}
\newcommand{\Prim}{\operatorname{Prim}}
\newcommand{\MSet}{\operatorname{MSet}}
\newcommand{\dpt}[1]{#1^{\langle 2\rangle}}
\newcommand{\spt}[1]{#1^{[2]}}
\newcommand{\D}{\mathrm{D}}
\newcommand{\eps}{\varepsilon}
\newcommand{\Rat}{\mathbb{Q}}
\DeclareMathOperator{\Imm}{Im}
\newcommand{\wc}{\overset{c}{\sim}}
\newcommand{\wcm}{\overset{cm}{\sim}}
\newcommand{\ww}{\overset{w}{\sim}}
\newcommand{\ordsum}{\oplus}

\title{\bfseries Length-four pattern avoidance in Cayley permutations\\
via combinatorial species}

\author{Sebastian Song\\[2pt]
\normalsize Department of Mathematics, Harvard University\\
\normalsize Cambridge, MA, U.S.A.}

\date{August 2026}

\begin{document}
\maketitle

\begin{abstract}
\noindent
Cerbai, Claesson, Ernst and Golab~\cite{CCEG} initiated the study of
pattern-avoiding Cayley permutations through combinatorial species and resolved
every pattern of length at most three.  This report treats the length-four
patterns $1121$ and $1112$.  For $1121$, deleting the $1$'s gives a shorter
avoider, but reconstruction requires a weakly ordered pair of insertion gaps
that may coincide.  We encode this data by the $L$-species operation
$\dpt{F}[\ell]=F[\ell]\times\MSet_2(\ell)$, which records an unordered pair of
roots with repetition allowed.  The resulting species equations, together with
a convolution form, give
\[
  \Bigl(1-x-\tfrac{x^2}{2}\Bigr)\Cay(1121)''=(x+3)\Cay(1121)',
  \qquad
  \Bigl(1-x-\tfrac{x^2}{2}\Bigr)\Cay(1112)'=2\Cay(1112)-1 .
\]
The second equation implies the first, so $\Cay(1112)=\Cay(1121)$ as
$L$-species.  Their common generating series is
$\tfrac12\bigl(1+\bigl((2-\sqrt3)(x+1+\sqrt3)/(\sqrt3-1-x)\bigr)^{2/\sqrt3}\bigr)$,
with coefficients $1,1,3,13,74,522,4394,42982,\dots$.  Reversal and
complementation give six further patterns, producing an eight-element
Cayley-equivalence class; direct enumeration at length five separates this class
from every other length-four pattern.  The counting equivalence itself already
follows from Burstein and Mansour~\cite{BM} together with
\cite[Prop.~8.3]{CCEG}.  The contribution here is the $L$-species formulation,
the two-gap operation used for $1121$, and the resulting explicit generating
series.
\end{abstract}

\section{Introduction}
\label{sec:intro}

\subsection{Cayley permutations and the species programme}

A \emph{Cayley permutation} is a word $w=w_1w_2\cdots w_n$ of positive integers
with the property that if a letter $b$ occurs in $w$, then every positive
integer $a<b$ occurs in $w$ as well.  Equivalently, the set of letters of $w$ is
an initial segment $[k]=\{1,\dots,k\}$ of the positive integers.  These words
were named after Cayley by Mor and Fraenkel~\cite{MorFraenkel}, in recognition
of Cayley's 1859 enumeration~\cite{Cayley} of a class of plane trees whose
counting sequence
\[
  \frac{1}{2-e^{x}} \;=\; 1+x+3\cdot\frac{x^2}{2!}+13\cdot\frac{x^3}{3!}
  +75\cdot\frac{x^4}{4!}+541\cdot\frac{x^5}{5!}+\cdots
\]
is the sequence of Fubini numbers, \texttt{A000670} in the OEIS~\cite{OEIS}.
Cayley permutations of length $n$ are in bijection with ballots (ordered set
partitions) of $[n]$ and with weak orders on $[n]$, and travel also under the
names packed word, surjective word, Fubini word and initial word;
see~\cite[\S1]{CCEG} for this history and the many guises of these objects.

Pattern avoidance here differs from the permutation case in one essential
respect: because letters may repeat, an occurrence of a pattern must reproduce
not only the strict inequalities of the pattern but also its \emph{equalities}.
That is what makes patterns such as $112$ and $121$ meaningful, and what makes
the subject richer than the classical one.

Cerbai, Claesson, Ernst and Golab~\cite{CCEG} initiated a systematic study of
this problem using Joyal's theory of combinatorial species~\cite{Joyal,BLL}, in
the $L$-species (linear species) formulation forced on us by the fact that
pattern containment refers to the order of positions in a word.  Their paper
obtains species equations, generating series and counting formulas for
\emph{every} pattern of length at most three, and organises the answers into the
three Cayley-equivalence classes
\[
  \{111\},\qquad \{112,121,122,211,212,221\},\qquad
  \{123,132,213,231,312,321\}
\]
of~\cite[Prop.~8.1]{CCEG}.  The natural next question --- and the one this
report addresses --- is what happens at length four.

\subsection{Why length four is harder}
\label{ssec:why-hard}

There are $75$ Cayley permutations of length four against $13$ of length three,
but the real difficulty is not size; it is that the recursive decompositions
used in~\cite{CCEG} stop closing up.  Each of those decompositions peels off a
single distinguished feature --- the block containing the maximum, the run of
copies of the largest letter --- and the data one must remember to reverse the
peeling is either nothing or a single distinguished position, which is exactly
what \emph{pointing} $F^{\bullet}=X\cdot F'$ records.

At length four this fails in an instructive way.  Let $w$ avoid $p=1121$.
Deleting every $1$ from $w$ and decrementing what remains gives a shorter
$1121$-avoider $v$ (\cref{lem:reduction}), so a recursion is available; but to
rebuild $w$ one must know where the $1$'s went.  Avoidance pins their shape down
completely (\cref{lem:shape}: all $1$'s after the first form one consecutive
block), so the configuration is determined by a pair of gaps $g_1\le g_2$ of
$v$.  The two gaps may coincide, and their order is not part of the data.
Ordered double pointing allows coincidence but distinguishes the two roots, so
it counts the off-diagonal configurations twice.  This motivates the symmetric
operation introduced in \cref{sec:dpt}.

\subsection{Results}
\label{ssec:results}

\Cref{sec:dpt} defines, for an $L$-species $F$, the species
$\dpt{F}[\ell]=F[\ell]\times\MSet_2(\ell)$ of \emph{$F$-structures carrying an
unordered pair of roots with repetition allowed}, where $\MSet_2(\ell)$ is the
set of two-element multisets drawn from $\ell$.  It is again an $L$-species, it
satisfies $\lvert\dpt{F}[r]\rvert=\binom{r+1}{2}\lvert F[r]\rvert$, it decomposes
as $\dpt{F}=\spt{F}+F^{\bullet}$ with $\spt{F}$ carrying an unordered pair of
\emph{distinct} roots, and $\dpt{F}(x)=\tfrac12x^2F''(x)+xF'(x)$.  With it we
prove the following (\cref{prop:1121eq,prop:1112eq}).

\begin{theorem}[Species equations]
\label{thm:main-eqs}
Let $F=\Cay(1121)$ and $G=\Cay(1112)$.  Then, as $L$-species,
\begin{align}
  F &= 1+\bigl(F+F^{\bullet}\bigr)\odot X
        +\bigl(F+F^{\bullet}+\dpt{F}\bigr)\odot E_{\ge2},
        \label{eq:intro1121}\\
  G' &= \Cay(111)\cdot\bigl(2G-1\bigr).
        \label{eq:intro1112}
\end{align}
\end{theorem}

\Cref{sec:normalform} develops what we call a \emph{convolution normal form}.
One regrouping turns~\eqref{eq:intro1121} into
$F=1+(F+F^{\bullet})\ast E+\dpt{F}\ast E_+$, in which every non-constant term is
a convolution against $E$ or $E_+$.  These lie in $\ker(\D-1)$ and
$\ker\D(\D-1)$, and a convolution inherits the annihilator of either factor up
to a boundary term (\cref{lem:inherit}), so a \emph{single} application of
$\D(\D-1)$ annihilates every inhomogeneous piece at once and replaces each
convolution by its boundary value --- no recurrence and no term-by-term
bookkeeping.  The outcome (\cref{thm:odes}) is
\[
  \Bigl(1-x-\frac{x^2}{2}\Bigr)F''(x)=(x+3)F'(x),
  \qquad
  \Bigl(1-x-\frac{x^2}{2}\Bigr)G'(x)=2G(x)-1,
\]
each with $F(0)=G(0)=1$ and $F'(0)=G'(0)=1$.  Differentiating the equation for
$G$ produces precisely that for $F$, with matching initial data; since a linear
equation with these initial conditions has a unique formal power series
solution, we obtain the following (\cref{thm:equiv,cor:eightclass}).

\begin{theorem}
\label{thm:intro-equiv}
$\Cay(1112)=\Cay(1121)$ as $L$-species, and
\begin{equation}
\label{eq:intro-closed}
  \Cay(1112)(x)=\Cay(1121)(x)
  =\frac12\left(1+\left(\frac{(2-\sqrt3)\,(x+1+\sqrt3)}{\sqrt3-1-x}
     \right)^{\!2/\sqrt3}\right).
\end{equation}
Consequently the eight patterns
\[
  1112,\;1121,\;1211,\;1222,\;2111,\;2122,\;2212,\;2221
\]
are all Cayley-equivalent, with common counting sequence
\[
  1,\,1,\,3,\,13,\,74,\,522,\,4394,\,42982,\,479112,\,5994616,\,83188808,\dots
\]
satisfying $a_n=(n+1)a_{n-1}+\binom{n-1}{2}a_{n-2}$ for $n\ge2$.
\end{theorem}

The eight patterns form the union of the two symmetry classes
$\{1112,1222,2111,2221\}$ and $\{1121,1211,2122,2212\}$, so
\cref{thm:intro-equiv} is exactly what is needed to fuse them into one class.
Together with the singleton class $\{1111\}$ treated in \cref{sec:1111}, this
accounts for three of the six symmetry classes of length-four patterns with
$\max(p)\le2$; the three that remain are discussed in \cref{prob:22}.

\subsection{Relation to previous work}
\label{ssec:priority}

The case $1111$ is already contained in \cite[Ex.~4.1]{CCEG}:
$\Cay(1^k)=\Bal(1^k)=L(E_1+\cdots+E_{k-1})$.  For $k=4$ this gives the
sequence $1,1,3,13,74,530,4550,\dots$, which is \texttt{A189886} in the
OEIS~\cite{OEIS}.  We include \cref{sec:1111} as a short warm-up and to fix
notation.

The equivalence of the eight patterns in \cref{thm:intro-equiv} is also known at
the word level.  Burstein and Mansour define
$v_{m,\ell}=1^m2\,1^\ell$ and prove that all such patterns with the same
$m+\ell$ are word-equivalent \cite[Cor.~14]{BM}; the proof of their
\cite[Thm.~13]{BM} also analyzes the number and placement of the smallest
letter, including the consecutive-block restriction that underlies
\cref{lem:shape}.  Jel\'inek and Mansour's classification gives the same
word-equivalence~\cite{JM}.  By \cite[Prop.~8.3]{CCEG}, word-equivalence is
equivalent to Cayley-max-equivalence, so these results already imply the
Cayley-equivalence considered here.

Our contribution is therefore the species formulation rather than the counting
equivalence itself.  We encode the two-gap data for $1121$ by $\dpt F$, derive
the species equations~\eqref{eq:intro1121} and~\eqref{eq:intro1112}, and use
them to obtain the closed generating series in \eqref{eq:intro-closed}.  As of
August 2026, we have not found the sequence
$1,1,3,13,74,522,4394,42982,479112$ in the OEIS.  \Cref{sec:wilf} gives a more
detailed comparison with the word-level results.

\section{Preliminaries}
\label{sec:prelim}

Our conventions follow~\cite{CCEG} throughout, and we refer to Bergeron,
Labelle and Leroux~\cite{BLL} and to Claesson~\cite{ClaessonTwelvefold} for
species theory.  Nothing in this section is new; it is included so that the
report is self-contained.

\subsection{Cayley permutations and ballots}

For $n\ge0$ put $[n]=\{1,2,\dots,n\}$, with $[0]=\emptyset$.

\begin{definition}
A \emph{Cayley permutation} of length $n$ is a function $w\colon[n]\to[n]$ with
$\Imm(w)=[k]$ for some $k\le n$.  We write $w$ in one-line notation
$w=w_1w_2\cdots w_n$ with $w_i=w(i)$, and we let $\max(w)=\max_i w_i$ denote
its largest letter.  We write $\Cay[n]$ for the set of Cayley permutations of
length $n$.
\end{definition}

Thus $\Cay[0]=\{\eps\}$, $\Cay[1]=\{1\}$ and $\Cay[2]=\{11,12,21\}$.
For a longer example, $31342224\in\Cay$ while $31352225\notin\Cay$, since
the letter $5$ occurs but $4$ does not.

A \emph{ballot} on a finite set $U$ is a sequence $B_1B_2\cdots B_k$ of pairwise
disjoint nonempty subsets of $U$ with $\bigcup_iB_i=U$; the $B_i$ are its
\emph{blocks}.  Sending $w$ to $B_1B_2\cdots B_k$ with
$k=\lvert\Imm(w)\rvert$ and $B_i=w^{-1}(\{i\})$ is a bijection from Cayley
permutations to ballots, and in fact an isomorphism of species
$\Cay=\Bal$~\cite[Prop.~3.2]{CCEG}, and we move freely between the two pictures.
The translation is worth stating once, since the two coordinates are easy to
confuse: \emph{the elements of the blocks are the positions of $w$, and the
index of a block is the letter of $w$ at those positions.}  So ``$B_p$ precedes
$B_q$'' means the letter $p$ is smaller than the letter $q$, ``$B_p$ contains
$a$ and $b$'' means $w_a=w_b=p$, and $\max(w)$ is the number of blocks.

\subsection{Pattern containment}

\begin{definition}
Let $w=w_1\cdots w_n\in\Cay[n]$ and $p=p_1\cdots p_m\in\Cay[m]$.  We say $w$
\emph{contains} $p$ if there are indices $1\le i_1<i_2<\cdots<i_m\le n$ such
that for all $1\le a,b\le m$,
\[
  w_{i_a}<w_{i_b}\iff p_a<p_b
  \qquad\text{and}\qquad
  w_{i_a}=w_{i_b}\iff p_a=p_b .
\]
Otherwise $w$ \emph{avoids} $p$.  We write $\Cay(p)$ for the class of
$p$-avoiding Cayley permutations, and $\Bal(p)$ for its image under the ballot
bijection.
\end{definition}

The requirement that equalities be reproduced, and not merely inequalities, is
what distinguishes this notion from classical permutation patterns.  Spelling it
out for the three patterns of this report:

\begin{remark}
\label{rem:whatpatternsmean}
Let $w\in\Cay[n]$.  Then
\begin{itemize}[leftmargin=2em]
\item $w$ contains $1111$ iff some letter occurs at least four times;
\item $w$ contains $1112$ iff there are $i<j<k<\ell$ with
      $w_i=w_j=w_k<w_\ell$;
\item $w$ contains $1121$ iff there are $i<j<k<\ell$ with
      $w_i=w_j=w_\ell<w_k$.
\end{itemize}
In words: $1112$ asks for three equal entries followed by a strictly larger
one, while $1121$ asks for three equal entries with a strictly larger one
wedged between the second and the third.
\end{remark}

In ballot language, $w$ contains $1112$ iff some block $B_p$ contains three
elements $a<b<c$ and some later block $B_q$ ($q>p$) contains an element $d>c$.
We will use this form in \cref{sec:1112}.

\subsection{Symmetry and equivalence}

Given $w=w_1\cdots w_n\in\Cay[n]$, its \emph{reverse} and \emph{complement} are
\[
  r(w)=w_n\cdots w_1,
  \qquad
  c(w)=\bigl(\max(w)+1-w_1\bigr)\cdots\bigl(\max(w)+1-w_n\bigr).
\]
Both are bijections of $\Cay[n]$ that preserve pattern containment in the
appropriate sense, so for any pattern $p$ the four patterns
$p,r(p),c(p),(r\circ c)(p)$ have equinumerous avoidance classes; this set is
the \emph{symmetry class} of $p$.  Following~\cite[\S4,\S8]{CCEG}, patterns $p$
and $q$ are
\begin{itemize}[leftmargin=2em]
\item \emph{Cayley-equivalent}, $p\wc q$, if
  $\lvert\Cay(p)[n]\rvert=\lvert\Cay(q)[n]\rvert$ for all $n$;
\item \emph{Cayley-max-equivalent}, $p\wcm q$, if
  $\lvert\Cay_k(p)[n]\rvert=\lvert\Cay_k(q)[n]\rvert$ for all $k,n$, where
  $\Cay_k(p)[n]=\{w\in\Cay(p)[n]:\max(w)=k\}$;
\item \emph{word-equivalent}, $p\ww q$, if
  $\lvert[k]^n(p)\rvert=\lvert[k]^n(q)\rvert$ for all $k,n$, where $[k]^n(p)$
  is the set of $p$-avoiding words of length $n$ over $[k]$.
\end{itemize}
Clearly ${\wcm}\Rightarrow{\wc}$, and by~\cite[Prop.~8.3]{CCEG} we have
${\ww}\Leftrightarrow{\wcm}$.  These distinctions matter in
\cref{sec:wilf,sec:open}, and we will be careful to say which of them a given
statement establishes.

\begin{example}
\label{ex:symclasses}
Since $r(1112)=2111$, $c(1112)=2221$ and $(rc)(1112)=1222$, while
$r(1121)=1211$, $c(1121)=2212$ and $(rc)(1121)=2122$, the two symmetry classes are
\[
  \{1112,1222,2111,2221\},\qquad \{1121,1211,2122,2212\}.
\]
They are disjoint, and their union is the eight-element set of
\cref{thm:intro-equiv}.  The pattern $1111$ is fixed by both maps, so its
symmetry class is a singleton.
\end{example}

\subsection{\texorpdfstring{$L$-species}{L-species}}

Let $\mathbb{L}$ be the category of finite totally ordered sets with
order-preserving bijections, and $\mathbb{B}$ the category of finite sets with
bijections.  An \emph{$L$-species} is a functor $F\colon\mathbb{L}\to\mathbb{B}$:
a rule assigning to each finite totally ordered set $\ell$ a finite set
$F[\ell]$ of \emph{$F$-structures}, and to each order-preserving bijection
$\sigma\colon\ell_1\to\ell_2$ a bijection
$F[\sigma]\colon F[\ell_1]\to F[\ell_2]$, functorially.  We write $F[n]$ for
$F[\ell]$ with $\lvert\ell\rvert=n$, and
\[
  F(x)=\sum_{n\ge0}\lvert F[n]\rvert\,\frac{x^n}{n!}
\]
for the associated exponential generating series.

Because pattern containment refers to the order of positions, every class
$\Cay(p)$ is naturally an $L$-species, with $\Cay(p)[\ell]$ the set of
$p$-avoiding Cayley permutations written on the ordered position set $\ell$.

The following standard fact is used constantly, and deserves to be isolated.

\begin{lemma}[{\cite[\S2]{CCEG}}]
\label{lem:Lspecies-series}
For $L$-species $F$ and $G$ we have $F=G$ if and only if $F(x)=G(x)$.
\end{lemma}

\begin{proof}
Necessity is immediate.  For sufficiency, suppose $F(x)=G(x)$, so that
$\lvert F[n]\rvert=\lvert G[n]\rvert$ for every $n$, and choose any bijection
$\alpha_n\colon F[n]\to G[n]$.  Given a finite totally ordered set $\ell$ with
$\lvert\ell\rvert=n$, let $\sigma_\ell\colon[n]\to\ell$ be the \emph{unique}
order-preserving bijection and put
$\alpha_\ell=G[\sigma_\ell]\circ\alpha_n\circ F[\sigma_\ell]^{-1}$; uniqueness
of $\sigma_\ell$ is what makes this well defined.  If $\tau\colon\ell_1\to\ell_2$
is the (again unique) order-preserving bijection between two such sets, then
$\sigma_{\ell_2}=\tau\circ\sigma_{\ell_1}$, and functoriality gives
$\alpha_{\ell_2}\circ F[\tau]=G[\tau]\circ\alpha_{\ell_1}$.  Thus
$(\alpha_\ell)_\ell$ is a natural isomorphism.  (Note that an \emph{arbitrary}
family of bijections need not be natural; the point is that transporting a
single bijection along the unique order-preserving maps always produces one.)
\end{proof}

\Cref{lem:Lspecies-series} is what licenses the style of argument used below and
in~\cite{CCEG}: to prove a species identity it suffices to exhibit, for each
$n$, a bijection between the structures of the two sides on a set of size $n$.
It is also what allows us to treat operations such as convolution as
commutative (\cref{rem:conv-comm}).

\begin{remark}[Ordinal factors as encodings]
\label{rem:encoding}
Several of our decompositions take a structure on $\ell$ apart into a smaller
structure of the same kind plus a bounded amount of extra data.  The smaller
structure lives on a set of positions which is \emph{not} an initial segment of
$\ell$ --- for instance the positions of $w$ not occupied by the letter $1$ ---
and we always transport it to the initial segment of the appropriate size by the
unique order-preserving bijection, so no choice is involved.  A factor
$A\odot B$ in one of our species equations is therefore to be read as a
\emph{canonical encoding}: ``an $A$-structure on a shorter position set, together
with a $B$-structure recording how many letters were removed'', not as a literal
assertion about where letters sit in the original word.
\end{remark}

\subsection{Operations and the dictionary}
\label{ssec:dictionary}

We use the following $L$-species: $1$ (supported on the empty set only), $X$
(singletons), $E$ (sets: one structure on every finite ordered set), $E_n$ (sets
of cardinality $n$), $E_+=\sum_{n\ge1}E_n$ (nonempty sets),
$E_{\ge2}=\sum_{n\ge2}E_n$, $L$ (linear orders), and $\Bal=L(E_+)$ (ballots).
We record the operations we need.

\begin{itemize}[leftmargin=2em]
\item \textbf{Sum.} $(F+G)[\ell]=F[\ell]\sqcup G[\ell]$; \
      $(F+G)(x)=F(x)+G(x)$.
\item \textbf{Product.} $(F\cdot G)[\ell]=\bigsqcup_{\ell=\ell_1\sqcup\ell_2}
      F[\ell_1]\times G[\ell_2]$, the disjoint union over \emph{all} splittings
      of the underlying set into two parts, each inheriting the order; \
      $(F\cdot G)(x)=F(x)G(x)$.
\item \textbf{Ordinal product.} $(F\odot G)[\ell]=
      \bigsqcup_{\ell=\ell_1\ordsum\ell_2}F[\ell_1]\times G[\ell_2]$, the sum
      over splittings of $\ell$ into an initial segment $\ell_1$ and a terminal
      segment $\ell_2$.
\item \textbf{Convolution.} $F\ast G=F\odot X\odot G$; \
      $(F\ast G)(x)=\int_0^xF(x-t)G(t)\,dt$, with the Leibniz rule
      \begin{equation}
      \label{eq:leibniz}
        \frac{d}{dx}\bigl(F\ast G\bigr)(x)=F(0)\,G(x)+\bigl(F'\ast G\bigr)(x).
      \end{equation}
\item \textbf{Derivative.} $F'[\ell]=F[1\ordsum\ell]$, equivalently
      $F'[\ell]=F[\ell\ordsum1]$; \ $F'(x)=\tfrac{d}{dx}F(x)$.  We use the
      second (append a new \emph{maximum}) convention in \cref{sec:1112}.
\item \textbf{Pointing.} $F^{\bullet}[\ell]=F[\ell]\times\ell$, an
      $F$-structure with a distinguished element (a \emph{root}); \
      $\lvert F^{\bullet}[n]\rvert=n\lvert F[n]\rvert$ and
      $F^{\bullet}(x)=xF'(x)$.  Equivalently $F^{\bullet}=X\cdot F'$.
\end{itemize}

Two consequences will be quoted often.  First, by the product rule and $X'=1$,
\begin{equation}
\label{eq:FplusFdot}
  F+F^{\bullet}=(X\cdot F)',
  \qquad\text{so}\qquad
  \bigl(F+F^{\bullet}\bigr)(x)=F(x)+xF'(x)=\bigl(xF(x)\bigr)'.
\end{equation}
Second, we record the two elementary decompositions of the set species that
drive \cref{sec:normalform}:
\begin{equation}
\label{eq:Edecomp}
  X+E_{\ge2}=E_+,
  \qquad
  E_+=X\odot E,
  \qquad
  E_{\ge2}=X\odot E_+ .
\end{equation}
The first is trivial ($E_1=X$).  For the second, splitting a nonempty ordered
set into its minimum and the rest is a bijection onto $(X\odot E)$-structures;
the third is the same statement with ``rest'' required to be nonempty.

\begin{remark}
\label{rem:conv-comm}
Convolution is commutative, $F\ast G=G\ast F$: the series
$\int_0^xF(x-t)G(t)dt$ is symmetric in $F$ and $G$, so
\cref{lem:Lspecies-series} applies.  (The obvious map $F\odot X\odot G\to
G\odot X\odot F$ is not an isomorphism of $L$-species on the nose; it is
\cref{lem:Lspecies-series} that rescues the statement.)
\end{remark}

Finally, the generating series we need from~\cite{CCEG}:
\[
  1(x)=1,\quad X(x)=x,\quad E(x)=e^x,\quad E_+(x)=e^x-1,\quad
  E_{\ge2}(x)=e^x-1-x,\quad L(x)=\frac{1}{1-x},
\]
and $\Cay(x)=\Bal(x)=1/(2-e^x)$.

\section{Warm-up: the pattern \texorpdfstring{$1111$}{1111}}
\label{sec:1111}

This section is expository.  The species equation is a specialisation
of~\cite[Ex.~4.1]{CCEG}, and the counting sequence is already in the
literature.  We include it because it exhibits the method in its easiest
instance and because the explicit closed form below is convenient to have.

\subsection{The species equation}

\begin{proposition}[{\cite[Ex.~4.1]{CCEG}}]
\label{prop:1k}
For $k\ge2$,
\[
  \Cay(1^k)=\Bal(1^k)=L\bigl(E_1+E_2+\cdots+E_{k-1}\bigr),
  \qquad
  \Cay(1^k)(x)=\Bigl(1-\sum_{i=1}^{k-1}\frac{x^i}{i!}\Bigr)^{\!-1}.
\]
\end{proposition}

\begin{proof}[Proof sketch]
Exactly as in \cref{rem:whatpatternsmean}, a Cayley permutation contains $1^k$
if and only if some letter occurs at least $k$ times, so a ballot avoids $1^k$
precisely when every block has size at most $k-1$; and a ballot is a linear
order of nonempty blocks.
\end{proof}

Specialising to $k=4$:

\begin{corollary}
\label{cor:1111}
$\Cay(1111)=L(E_1+E_2+E_3)$ and
\[
  \Cay(1111)(x)=\frac{1}{1-x-\dfrac{x^2}{2}-\dfrac{x^3}{6}}
  =\frac{6}{6-6x-3x^2-x^3}.
\]
\end{corollary}

Thus $\lvert\Cay(1111)[n]\rvert$ is the number of ballots of $[n]$ with all
blocks of size at most three; this is \texttt{A189886} in~\cite{OEIS}, and a
column of the array \texttt{A276921}.

\subsection{Recurrence}

\begin{proposition}
\label{prop:1111rec}
Let $a_n=\lvert\Cay(1111)[n]\rvert$.  Then $a_0=a_1=1$, $a_2=3$, $a_3=13$, and
for $n\ge3$
\[
  a_n=n\,a_{n-1}+\binom{n}{2}a_{n-2}+\binom{n}{3}a_{n-3}.
\]
\end{proposition}

\begin{proof}
Write $A(x)=\Cay(1111)(x)$ and $P(x)=x+\tfrac{x^2}{2}+\tfrac{x^3}{6}$, so that
$A(x)\bigl(1-P(x)\bigr)=1$ by \cref{cor:1111}.  Extracting the coefficient of
$x^n/n!$ for $n\ge1$ and using
$\bigl[\tfrac{x^n}{n!}\bigr]\tfrac{x^j}{j!}A(x)=\binom{n}{j}a_{n-j}$ gives
$a_n-\sum_{j=1}^{3}\binom{n}{j}a_{n-j}=0$, which is the stated recurrence
(with the convention $a_m=0$ for $m<0$; the terms with $j>n$ vanish because
$\binom nj=0$).  For $n\le3$ every Cayley permutation of length $n$ avoids a
pattern of length four, so $a_n=\lvert\Cay[n]\rvert$, giving
$1,1,3,13$~\cite[\S3]{CCEG}.  Combinatorially the three terms record the size
$j\in\{1,2,3\}$ of the first block of the ballot.
\end{proof}

The first values are
\[
  1,\;1,\;3,\;13,\;74,\;530,\;4550,\;45570,\;521640,\;6717480,\;96117000,\dots
\]
Since $\lvert\Cay[4]\rvert=75$ and the only Cayley permutation of length four
containing $1111$ is $1111$ itself, $a_4=74$ as it must be.

\section{Symmetric double pointing with repetition}
\label{sec:dpt}

We first describe the gap data that the operation is meant to record.

\subsection{Gaps, and why pointing twice is not enough}
\label{ssec:gaps}

Let $v=v_1v_2\cdots v_r$ be a word.  Its \emph{gaps} are the $r+1$ slots
\[
  \_\;v_1\;\_\;v_2\;\_\;\cdots\;\_\;v_r\;\_
\]
into which a new letter may be inserted.  We call the first $r$ of them
\emph{nonterminal} --- the $i$-th nonterminal gap is the slot immediately to the
left of $v_i$, and we identify it with the position $i$ --- and the last one the
\emph{terminal} gap.  The gaps are linearly ordered from left to right, with the
terminal gap largest.

A pointed structure $F^{\bullet}[\ell]=F[\ell]\times\ell$ records exactly one
nonterminal gap, namely the one immediately to the left of the distinguished
position.  That is the right amount of data for every decomposition
in~\cite[\S5--\S6]{CCEG}, and for the pattern $1112$ in \cref{sec:1112}.  It is
\emph{not} enough for $1121$: we shall see in \cref{lem:shape} that a
$1121$-avoider is rebuilt from its reduction by choosing a pair of gaps
$g_1\le g_2$, placing one copy of the new smallest letter in $g_1$ and the
remaining copies consecutively in $g_2$, the two groups merging when $g_1=g_2$.

Ordered double pointing gives
$(F^{\bullet})^{\bullet}[\ell]=F[\ell]\times\ell\times\ell$, of cardinality
$r^2\lvert F[r]\rvert$, and therefore records an ordered pair of roots.  It
allows the two roots to coincide, but when they are distinct it distinguishes
$(u,v)$ from $(v,u)$.  Thus every off-diagonal gap configuration is counted
twice while a diagonal configuration is counted once, so simply dividing by two
is incorrect.  The number of weakly ordered pairs drawn from $r$ gaps is
$\binom r2+r=\binom{r+1}{2}$.  This is the count encoded by $\dpt F$ below.

\subsection{The definition}

\begin{definition}[Symmetric double pointing with repetition]
\label{def:dpt}
Let $\ell$ be a finite totally ordered set and let $\MSet_2(\ell)$ denote the
set of two-element multisets drawn from the underlying set of $\ell$; that is,
the set of symbols $\{u,v\}_{\mathrm{multi}}$ with $u,v\in\ell$, subject to
$\{u,v\}_{\mathrm{multi}}=\{v,u\}_{\mathrm{multi}}$ and with $u=v$ permitted.
For an $L$-species $F$ define
\[
  \dpt{F}[\ell]=F[\ell]\times\MSet_2(\ell),
\]
so that a $\dpt{F}$-structure is a pair
$\bigl(s,\{u,v\}_{\mathrm{multi}}\bigr)$ with $s\in F[\ell]$ and $u,v\in\ell$.
For an order-preserving bijection $\sigma\colon\ell\to m$ set
\[
  \dpt{F}[\sigma]\bigl(s,\{u,v\}_{\mathrm{multi}}\bigr)
  =\bigl(F[\sigma](s),\{\sigma(u),\sigma(v)\}_{\mathrm{multi}}\bigr).
\]
We also write $\spt{F}[\ell]=F[\ell]\times\binom{\ell}{2}$ for the variant in
which the two roots are required to be \emph{distinct}.
\end{definition}

\begin{lemma}
\label{lem:dpt-functor}
$\dpt{F}$ and $\spt{F}$ are $L$-species, and
$\dpt{F}=\spt{F}+F^{\bullet}$.
\end{lemma}

\begin{proof}
Functoriality is immediate: $\dpt{F}[\mathrm{id}_\ell]=\mathrm{id}$, and
$\dpt{F}[\sigma\circ\tau]=\dpt{F}[\sigma]\circ\dpt{F}[\tau]$ because $F$ is a
functor and because $\sigma\mapsto(\text{induced map on multisets})$ is
functorial.  Each map $\dpt{F}[\sigma]$ is a bijection since $F[\sigma]$ is and
$\sigma$ is.  Finally, a two-element multiset from $\ell$ either has two
distinct entries, contributing a $\spt{F}$-structure, or is a doubled single
element $\{u,u\}_{\mathrm{multi}}$, which is the same datum as a single root
$u\in\ell$; this splitting is preserved by all transports, giving
$\dpt{F}=\spt{F}+F^{\bullet}$.
\end{proof}

\begin{proposition}[Cardinality and generating series]
\label{prop:dpt-series}
If $\lvert\ell\rvert=r$ then
\[
  \bigl\lvert\spt{F}[r]\bigr\rvert=\binom{r}{2}\lvert F[r]\rvert,
  \qquad
  \bigl\lvert\dpt{F}[r]\bigr\rvert=\binom{r+1}{2}\lvert F[r]\rvert,
\]
and consequently
\begin{equation}
\label{eq:dptseries}
  \spt{F}(x)=\tfrac12x^2F''(x),
  \qquad
  \dpt{F}(x)=\tfrac12x^2F''(x)+xF'(x).
\end{equation}
Moreover $\binom{r+1}{2}$ is precisely the number of weakly ordered pairs
$g_1\le g_2$ of nonterminal gaps of a word of length $r$.
\end{proposition}

\begin{proof}
The number of $2$-subsets of an $r$-set is $\binom r2$ and the number of
$2$-multisets is $\binom{r+1}{2}$, giving the cardinalities.  Writing
$F(x)=\sum_n\lvert F[n]\rvert x^n/n!$ we have
\[
  x^2F''(x)=\sum_{n\ge0}n(n-1)\lvert F[n]\rvert\frac{x^n}{n!},
  \qquad
  xF'(x)=\sum_{n\ge0}n\lvert F[n]\rvert\frac{x^n}{n!},
\]
so $\tfrac12x^2F''(x)$ has coefficients $\binom n2\lvert F[n]\rvert$ and
$\tfrac12x^2F''+xF'$ has coefficients
$\bigl(\binom n2+n\bigr)\lvert F[n]\rvert=\binom{n+1}{2}\lvert F[n]\rvert$.
This proves~\eqref{eq:dptseries}, and is simply the series avatar of
$\dpt{F}=\spt{F}+F^{\bullet}$ from \cref{lem:dpt-functor}.  For the last claim,
a word of length $r$ has $r$ nonterminal gaps and the weakly ordered pairs drawn
from an $r$-element linearly ordered set are exactly its $2$-multisets.
\end{proof}

\begin{remark}[Integrality]
\label{rem:integrality}
The factor $\tfrac12$ in~\eqref{eq:dptseries} is a division in the ring
$\Rat[[x]]$ of generating series.  At the level of structures,
$\MSet_2(\ell)$ may equivalently be viewed as the orbit set of
$\ell\times\ell$ under the swap action.  The action is not free: the diagonal
pairs are fixed.  This is why the naive cardinality $r^2/2$ is wrong, whereas
the orbit set has the integer cardinality $\binom{r+1}{2}$ used above.
\end{remark}

The obvious generalisation $F^{\langle m\rangle}[\ell]=F[\ell]\times\MSet_m(\ell)$,
of cardinality $\binom{r+m-1}{m}\lvert F[r]\rvert$, is what we expect longer
patterns to require; see \cref{prob:longer}.

\section{The species equation for \texorpdfstring{$\Cay(1121)$}{Cay(1121)}}
\label{sec:1121}

Throughout this section $F=\Cay(1121)$.

\subsection{The reduction}

\begin{definition}
\label{def:reduction}
Let $w\in\Cay[n]$ be nonempty.  The \emph{reduction} of $w$ is the word $v$
obtained by deleting every occurrence of the letter $1$ from $w$ and then
subtracting $1$ from each remaining letter.
\end{definition}

\begin{example}
$w=2311411\;\longrightarrow\;234\;\longrightarrow\;v=123$.
\end{example}

\begin{lemma}
\label{lem:reduction}
Let $w\in\Cay[n]$ be nonempty with reduction $v$.  Then $v$ is a Cayley
permutation, and $w$ contains $1121$ with repeated letter $>1$ if and only if
$v$ contains $1121$.  In particular, if $w\in F$ then $v\in F$.
\end{lemma}

\begin{proof}
Deleting the smallest letter and shifting the rest down by one keeps the set of
letters an initial segment, so $v\in\Cay$.  An occurrence of $1121$ in $w$ whose
repeated letter is some $c>1$ involves four entries all of which are $>1$; these
four entries survive the deletion, and the deletion followed by the shift is
strictly order-preserving on them, so they form an occurrence of $1121$ in $v$.
Conversely, any occurrence of $1121$ in $v$ pulls back to an occurrence in $w$
whose repeated letter is $>1$, since inserting letters and adding $1$ to all
letters preserves the relative order and the equalities of the surviving
entries.
\end{proof}

Consequently every nonempty $w\in F$ arises from a shorter $v\in F$ by adding
$1$ to every letter of $v$ and then inserting some number $m\ge1$ of copies of
the new letter $1$ into the gaps of $v$.  Note $m\ge1$ always: a nonempty Cayley
permutation must contain the letter $1$.  The entire problem is therefore: how
many $1$'s, and into which gaps?

\subsection{The shape lemma}

\begin{lemma}[Shape of the $1$'s]
\label{lem:shape}
Let $w\in\Cay[n]$ and let $p_1<p_2<\cdots<p_m$ be the positions of the letter
$1$ in $w$.  Then $w$ contains an occurrence of $1121$ whose repeated letter is
$1$ if and only if $m\ge3$ and the positions $p_2,p_3,\dots,p_m$ are not
consecutive, i.e.\ $p_{j+1}\ne p_j+1$ for some $2\le j\le m-1$.
\end{lemma}

\begin{proof}
($\Leftarrow$)  Suppose $m\ge3$ and $p_{j+1}>p_j+1$ for some $j\ge2$.  Then
there is a position $q$ with $p_j<q<p_{j+1}$, and $w_q\ne1$ since $q$ is not one
of the $p_i$; hence $w_q>1$.  As $j\ge2$ we have $p_1<p_j<q<p_{j+1}$, and
\[
  w_{p_1}=w_{p_j}=w_{p_{j+1}}=1<w_q,
\]
which by \cref{rem:whatpatternsmean} is an occurrence of $1121$ with repeated
letter $1$.

($\Rightarrow$)  Suppose $w$ has an occurrence $i<j<k<\ell$ with
$w_i=w_j=w_\ell=1<w_k$.  Then $i,j,\ell$ are three distinct positions of the
letter $1$, so $m\ge3$.  Moreover $j\ge p_2$, because $j$ is a position of a $1$
strictly to the right of the position $i$ of another $1$.  Let $t$ be the
largest index with $p_t<k$; such $t$ exists since $p$ ranges over positions of
$1$'s and $j<k$ with $w_j=1$, and $p_t\ge j\ge p_2$ gives $t\ge2$.  Also
$t<m$, because $\ell>k$ is a position of a $1$, so $p_{t+1}$ exists and
$p_{t+1}>k$ by maximality of $t$.  Hence $p_t<k<p_{t+1}$ with $2\le t\le m-1$,
so $p_{t+1}>p_t+1$ and the positions $p_2,\dots,p_m$ are not consecutive.
\end{proof}

\begin{remark}
\label{rem:shape-picture}
Informally: \emph{avoiding $1121$ forces all $1$'s after the first into one
consecutive block.}  Schematically the admissible configurations are
\[
  \cdots1\cdots,\qquad
  \cdots\underbrace{11\cdots1}_{\text{one block}}\cdots,\qquad
  \cdots1\cdots\underbrace{11\cdots1}_{\text{one block}}\cdots,
\]
where a possibly isolated first $1$ may or may not merge with the trailing
block.  Note that the statement of \cref{lem:shape} is vacuous for $m\le2$,
consistent with the fact that an occurrence of $1121$ with repeated letter $1$
requires three $1$'s.  This is the restriction used in the decomposition below.
\end{remark}

\subsection{The decomposition}
\label{ssec:1121decomp}

Let $w\in F[n]$ be nonempty with reduction $v\in F[r]$, and let $m=n-r\ge1$ be
the number of $1$'s in $w$.  We read off the data needed to rebuild $w$ from
$v$.

\medskip\noindent
\textbf{Case $m=1$.}  The single $1$ occupies one gap of $v$.  If it is the
terminal gap, no further data is needed and we obtain an $F\odot X$ structure.
If it is a nonterminal gap, we record it by pointing at the position of $v$
immediately to its right, obtaining an $F^{\bullet}\odot X$ structure.  (In both
cases the terminal factor $X$ records $m=1$; recall \cref{rem:encoding}.)
Together these contribute
\[
  \bigl(F+F^{\bullet}\bigr)\odot X .
\]

\medskip\noindent
\textbf{Case $m\ge2$.}  By \cref{lem:shape} the positions
$p_2,\dots,p_m$ are consecutive, so the $1$'s occupy at most two gaps of $v$:
the gap $g_1$ containing $p_1$ and the gap $g_2$ containing the block
$p_2,\dots,p_m$.  These satisfy $g_1\le g_2$, and $g_1=g_2$ exactly when
$p_2=p_1+1$, i.e.\ when all $m$ copies of $1$ are consecutive.  Conversely, the
pair $(m,g_1\le g_2)$ determines the configuration: place one $1$ in $g_1$ and
the remaining $m-1$ consecutively in $g_2$, merging if $g_1=g_2$.  There are
three subcases, according to how many of $g_1\le g_2$ are nonterminal.

\begin{center}
\begin{tabular}{@{}lll@{}}
\toprule
gaps $g_1\le g_2$ & data recorded & contribution\\
\midrule
both terminal & none & $F\odot E_{\ge2}$\\
$g_1$ nonterminal, $g_2$ terminal & one root & $F^{\bullet}\odot E_{\ge2}$\\
both nonterminal & unordered pair, repetition allowed & $\dpt{F}\odot E_{\ge2}$\\
\bottomrule
\end{tabular}
\end{center}

The remaining combination, $g_1$ terminal and $g_2$ nonterminal, cannot occur:
the terminal gap is the largest gap, so $g_1$ terminal and $g_1\le g_2$ force
$g_2$ terminal too.  The weak ordering excludes this case automatically.  In every subcase the
terminal factor $E_{\ge2}$ records the number $m\ge2$ of inserted $1$'s.  Hence
words with $m\ge2$ contribute
\[
  \bigl(F+F^{\bullet}+\dpt{F}\bigr)\odot E_{\ge2}.
\]

\medskip\noindent
\textbf{Case $m=0$.}  Only $w=\eps$, contributing $1$.

\subsection{The equation}

\begin{proposition}
\label{prop:1121eq}
Let $F=\Cay(1121)$.  Then, as $L$-species,
\begin{equation}
\label{eq:1121}
  F=1+\bigl(F+F^{\bullet}\bigr)\odot X
     +\bigl(F+F^{\bullet}+\dpt{F}\bigr)\odot E_{\ge2}.
\end{equation}
\end{proposition}

\begin{proof}
By \cref{lem:Lspecies-series} it suffices to give, for each $n$, mutually
inverse maps between $F[n]$ and the structures of the right-hand side on a set
of size $n$; naturality is then automatic, and the transport of the reduced word
to an initial segment is by the unique order-preserving bijection as in
\cref{rem:encoding}.

\emph{From a word to a structure.}  Let $w\in F[\ell]$ with
$\lvert\ell\rvert=n$.  If $w=\eps$, send it to the unique structure of
$1[\emptyset]$.  Otherwise let $v$ be the reduction of $w$
(\cref{lem:reduction}), so $v\in F$, and let $m\ge1$ be the number of $1$'s of
$w$.  Apply the case analysis of \cref{ssec:1121decomp}: if $m=1$ we obtain an
$F\odot X$ or $F^{\bullet}\odot X$ structure according as the $1$ sits in the
terminal or a nonterminal gap of $v$; if $m\ge2$ we obtain an
$F\odot E_{\ge2}$, $F^{\bullet}\odot E_{\ge2}$ or $\dpt F\odot E_{\ge2}$
structure according as neither, exactly one, or both of the two gaps
$g_1\le g_2$ supplied by \cref{lem:shape} are nonterminal.  The terminal factor
records $m$.

\emph{From a structure to a word.}  A structure on the right-hand side
determines a word $v\in F$, an integer $m\ge1$, and the gap or gaps of $v$ into
which the $1$'s are to be placed.  Add $1$ to every letter of $v$ and insert $m$
copies of $1$ as recorded.  The result $w$ is a Cayley permutation: the inserted
$1$'s supply the new smallest letter, and the shifted letters of $v$ occupy the
values $2,3,\dots,\max(v)+1$, so the set of letters of $w$ is again an initial
segment.

\emph{$w$ avoids $1121$.}  Any occurrence of $1121$ in $w$ has repeated letter
either $>1$ or $=1$.  In the first case, \cref{lem:reduction} produces an
occurrence in $v$, contradicting $v\in F$.  In the second case, the construction
places all $1$'s after the first as a single consecutive block --- if $g_1<g_2$
the block is $p_2,\dots,p_m$ inside $g_2$, and if $g_1=g_2$ all $m$ copies are
consecutive, so in particular $p_2,\dots,p_m$ are --- which by \cref{lem:shape}
rules out such an occurrence.

The two constructions are mutually inverse: reduction undoes the insertion by
definition, and the recorded data $(m,g_1\le g_2)$ is exactly what
\cref{lem:shape} shows the positions of the $1$'s to be equivalent to.  This
proves~\eqref{eq:1121}.
\end{proof}

Using $X+E_{\ge2}=E_+$ from~\eqref{eq:Edecomp} and distributing $\odot$ over
$+$, equation~\eqref{eq:1121} may be rewritten in either of the forms
\begin{align}
  F&=1+F\odot E_++F^{\bullet}\odot X+F^{\bullet}\odot E_{\ge2}
       +\dpt{F}\odot E_{\ge2},
  \label{eq:1121expanded}\\
  F&=1+\bigl(F+F^{\bullet}\bigr)\odot E_++\dpt{F}\odot E_{\ge2}.
  \label{eq:1121regrouped}
\end{align}
Form~\eqref{eq:1121regrouped} is the one we shall use: combinatorially,
$(F+F^{\bullet})\odot E_+$ is now the uniform statement ``insert a block of at
least one new smallest letter, recording at most one gap'', with $E_+$ recording
the block size, and the remaining term $\dpt F\odot E_{\ge2}$ is the genuinely
two-gap case.  \Cref{sec:normalform} explains why this regrouping is the crucial
step.

\subsection{A first consequence: the recurrence}

Before turning to generating functions, we record the recurrence that
\eqref{eq:1121} yields directly..

\begin{proposition}
\label{prop:1121rec}
Let $f_n=\lvert\Cay(1121)[n]\rvert$.  Then $f_0=f_1=1$ and, for $n\ge1$,
\begin{equation}
\label{eq:1121rec-raw}
  f_n=n\,f_{n-1}+\sum_{r=0}^{n-2}\binom{r+2}{2}f_r .
\end{equation}
Equivalently, for $n\ge2$,
\begin{equation}
\label{eq:1121rec}
  f_n=(n+1)f_{n-1}+\binom{n-1}{2}f_{n-2}.
\end{equation}
\end{proposition}

\begin{proof}
Take cardinalities in~\eqref{eq:1121}.  A structure of $A\odot B$ on a set of
size $n$ splits it as an initial segment of size $n-m$ and a terminal segment of
size $m$; since $\lvert X[m]\rvert=[m=1]$ and
$\lvert E_{\ge2}[m]\rvert=[m\ge2]$, we get
\[
  f_n=\bigl(f_{n-1}+(n-1)f_{n-1}\bigr)
     +\sum_{m\ge2}\Bigl(f_r+r f_r+\binom{r+1}{2}f_r\Bigr)\Big|_{r=n-m},
\]
using \cref{prop:dpt-series}.  The first bracket is $nf_{n-1}$, which is the
number of ways to insert a single $1$ into one of the $n$ gaps of a reduced word
of length $n-1$.  For the second, $1+r+\binom{r+1}{2}=\binom{r+2}{2}$, and $r$
ranges over $0,\dots,n-2$.  This is~\eqref{eq:1121rec-raw}.

For~\eqref{eq:1121rec}, write $S_n=\sum_{r=0}^{n-2}\binom{r+2}{2}f_r$, so that
$S_n-S_{n-1}=\binom n2f_{n-2}$ for $n\ge2$ (with $S_1=0$).  Subtracting
$f_{n-1}=(n-1)f_{n-2}+S_{n-1}$ from $f_n=nf_{n-1}+S_n$ gives
\[
  f_n=(n+1)f_{n-1}+\Bigl(\binom n2-(n-1)\Bigr)f_{n-2}
     =(n+1)f_{n-1}+\frac{(n-1)(n-2)}{2}f_{n-2},
\]
which is~\eqref{eq:1121rec}.  At $n=2$ the second term vanishes and
$f_2=3f_1=3$, as required.
\end{proof}

The first values are $1,1,3,13,74,522,4394,42982,479112,\dots$, consistent with direct enumeration.

\section{The species equation for \texorpdfstring{$\Cay(1112)$}{Cay(1112)}}
\label{sec:1112}

The pattern $1112$ is easier, and we handle it in the style
of~\cite[Prop.~6.1]{CCEG}, which treats $112$: work with ballots, differentiate
by appending a new maximal position, and split according to the block containing
it.  Throughout this section $G=\Cay(1112)=\Bal(1112)$, and we use the
derivative convention $G'[\ell]=G[\ell\ordsum1]$ from
\cref{ssec:dictionary}.

\subsection{A transfer lemma}

Recall from \cref{rem:whatpatternsmean} that a ballot $\varpi=B_1\cdots B_k$
contains $1112$ if and only if some block $B_p$ contains three elements
$a<b<c$ and some later block $B_q$ (with $q>p$) contains an element $d>c$.
Recall also from \cref{prop:1k} that $\Bal(111)$ consists of the ballots all of
whose blocks have size at most two.

\begin{lemma}
\label{lem:1112transfer}
Let $\varpi=B_1B_2\cdots B_k$ be a ballot on a finite set $U$, let $M=\max U$,
and suppose $M\in B_i$.  Put $\widetilde{B_i}=B_i\setminus\{M\}$ and let
\[
  T=\begin{cases}
      B_{i+1}\cdots B_k, & \widetilde{B_i}=\emptyset,\\[2pt]
      \widetilde{B_i}B_{i+1}\cdots B_k, & \widetilde{B_i}\ne\emptyset,
    \end{cases}
\]
a ballot on $U\setminus\bigl(B_1\cup\cdots\cup B_i\bigr)$ or on
$U\setminus\bigl(B_1\cup\cdots\cup B_{i-1}\cup\{M\}\bigr)$ respectively.  Then
\[
  \varpi\in\Bal(1112)
  \iff
  \Bigl(\lvert B_j\rvert\le2\ \text{for all }j<i\Bigr)
  \ \text{and}\ 
  T\in\Bal(1112).
\]
Equivalently, $\varpi$ avoids $1112$ if and only if the prefix
$P=B_1\cdots B_{i-1}$ is a $\Bal(111)$-structure and $T$ avoids $1112$.
\end{lemma}

\begin{proof}
($\Rightarrow$)  Suppose $\varpi$ avoids $1112$.  If $\lvert B_j\rvert\ge3$ for
some $j<i$, pick $a<b<c$ in $B_j$; then $M\in B_i$ with $i>j$ and $M>c$, so
$(a,b,c,M)$ is an occurrence of $1112$ --- a contradiction.  Hence
$\lvert B_j\rvert\le2$ for all $j<i$.  Next, $T$ is obtained from $\varpi$ by
deleting the blocks $B_1,\dots,B_{i-1}$ and the element $M$; the blocks of $T$
form a subsequence of the blocks of $\varpi$ (with $\widetilde{B_i}$ in place of
$B_i$), and the order on elements is inherited, so any occurrence of $1112$ in
$T$ is an occurrence in $\varpi$.  Therefore $T$ avoids $1112$.

($\Leftarrow$)  Suppose both conditions hold and let $a<b<c$ in $B_p$ and
$d>c$ in $B_q$, $q>p$, be an occurrence of $1112$ in $\varpi$.

If $p<i$ then $\lvert B_p\rvert\le2$, contradicting $a,b,c\in B_p$.

So $p\ge i$.  Suppose $M\in\{a,b,c\}$.  Since $M=\max U$ and $a<b<c$, this
forces $M=c$; but then $d>c=M$ is impossible.  Hence $M\notin\{a,b,c\}$, so
$a,b,c\in B_p\setminus\{M\}$, which is a block of $T$ (namely
$\widetilde{B_i}$ if $p=i$, and $B_p$ if $p>i$; in the former case
$\widetilde{B_i}\ne\emptyset$ since it contains $a$).  Suppose $d=M$.  Then
$q=i\le p$, contradicting $q>p$.  Hence $d\ne M$ and $d$ lies in the block
$B_q$ of $T$, which comes after the block containing $a,b,c$.  Thus
$(a,b,c,d)$ is an occurrence of $1112$ in $T$, contradicting
$T\in\Bal(1112)$.
\end{proof}

\subsection{The equation}

\begin{proposition}
\label{prop:1112eq}
Let $G=\Cay(1112)$.  Then, as $L$-species,
\begin{equation}
\label{eq:1112}
  G'=\Cay(111)\cdot G+\Cay(111)\cdot G_+
    =\Cay(111)\cdot\bigl(2G-1\bigr),
\end{equation}
where $G_+$ denotes the subspecies of $G$-structures on nonempty sets, so that
$G_+=G-1$.
\end{proposition}

\begin{proof}
Work with ballots and fix a finite totally ordered set $\ell$ with
$\lvert\ell\rvert=n$.  By definition $G'[\ell]=G[\ell\ordsum1]$; write $M$ for
the new maximum, so that $\ell\ordsum1$ has underlying set $\ell\cup\{M\}$ with
$M$ larger than everything in $\ell$.  We construct mutually inverse maps
between $\Bal(1112)[\ell\ordsum1]$ and
$\bigl(\Bal(111)\cdot\Bal(1112)+\Bal(111)\cdot\Bal_+(1112)\bigr)[\ell]$; by
\cref{lem:Lspecies-series} this proves~\eqref{eq:1112}.

\emph{Forward.}  Let $\varpi=B_1\cdots B_k\in\Bal(1112)[\ell\ordsum1]$ and let
$i$ be the index with $M\in B_i$.  Put $P=B_1\cdots B_{i-1}$, a ballot on
$S=B_1\cup\cdots\cup B_{i-1}\subseteq\ell$, and let
$\widetilde{B_i}=B_i\setminus\{M\}$ and $T$ be as in
\cref{lem:1112transfer}, a ballot on $\ell\setminus S$.  By
\cref{lem:1112transfer}, $P\in\Bal(111)[S]$ and $T\in\Bal(1112)[\ell\setminus S]$.
Send $\varpi$ to the pair $(P,T)$, placed
\begin{itemize}[leftmargin=2em]
\item in the summand $\Bal(111)\cdot\Bal(1112)$ if $\widetilde{B_i}=\emptyset$
      (that is, $B_i=\{M\}$), and
\item in the summand $\Bal(111)\cdot\Bal_+(1112)$ if
      $\widetilde{B_i}\ne\emptyset$, which is legitimate because then the first
      block of $T$ is $\widetilde{B_i}\ne\emptyset$, so $T$ is nonempty.
\end{itemize}
Since $\ell=S\sqcup(\ell\setminus S)$ with each part inheriting the order, this
is a structure of the stated product species.

\emph{Backward.}  Given $(P,T)$ with $P\in\Bal(111)[S]$ and
$T\in\Bal(1112)[\ell\setminus S]$, set
\[
  \varpi=\begin{cases}
    P\,\{M\}\,T, & \text{first summand},\\[2pt]
    P\,\bigl(C_1\cup\{M\}\bigr)\,C_2\cdots C_{\!\lvert T\rvert},
      &\text{second summand, where }T=C_1C_2\cdots,
  \end{cases}
\]
which is well defined since in the second case $T$ is nonempty.  In both cases
the block of $\varpi$ containing $M$ is preceded exactly by the blocks of $P$,
all of size at most two, and the associated $T$ of \cref{lem:1112transfer} is
the given $T$; so $\varpi\in\Bal(1112)[\ell\ordsum1]$ by that lemma.

The two maps are mutually inverse by construction, and both are visibly
compatible with order-preserving bijections.  Finally $G_+=G-1$ as species,
since $G[\emptyset]$ is a single structure (the empty ballot), so
$G+G_+=2G-1$.
\end{proof}

\begin{remark}
The two summands in~\eqref{eq:1112} have a clean interpretation: a pair $(P,T)$
with $T$ nonempty has exactly \emph{two} preimages --- one in which $M$ formed a
block by itself, and one in which $M$ was adjoined to the first block of $T$ ---
whereas a pair with $T$ empty has only one.  This is the same phenomenon as in
\cite[Prop.~6.1]{CCEG}, where $\Cay(112)'=L\cdot\Cay(112)+L\cdot\Cay_+(112)$;
the only change at length four is that the prefix, which for $112$ had to consist
of singletons and hence carried an $L$-structure, may now have blocks of size up
to two and hence carries a $\Bal(111)$-structure.
\end{remark}

Passing to generating series and writing $H(x)=\Cay(111)(x)$, we obtain from
\cref{prop:1112eq}, \cref{prop:1k} and the dictionary of
\cref{ssec:dictionary}:

\begin{corollary}
\label{cor:1112ode-raw}
With $G=\Cay(1112)$ and
$H(x)=\Cay(111)(x)=\dfrac{2}{2-2x-x^2}=\dfrac{1}{1-x-\frac{x^2}{2}}$,
\begin{equation}
\label{eq:1112series}
  G'(x)=H(x)\bigl(2G(x)-1\bigr),
  \qquad
  \text{equivalently}
  \qquad
  \frac{G'(x)}{2G(x)-1}=H(x),
\end{equation}
with $G(0)=1$.
\end{corollary}

\section{A convolution normal form and a single annihilator}
\label{sec:normalform}

Equation~\eqref{eq:1121} can be converted directly into a differential
equation after rewriting its ordinal products as convolutions.  The useful
point is that the set species $E$ and $E_+$ have simple annihilators, and these
annihilators pass through a convolution up to a boundary term.  After the
regrouping in \cref{prop:normalform}, one application of $\D(\D-1)$ clears both
convolution terms.  Throughout, $\D=\frac{d}{dx}$ acts on $\Rat[[x]]$, and we
identify an $L$-species with its generating series when convenient
(\cref{lem:Lspecies-series}).

\subsection{Annihilators}

\begin{lemma}
\label{lem:annihilators}
As generating series,
\[
  \D\cdot 1=0,
  \qquad
  (\D-1)E=0,
  \qquad
  \D(\D-1)E_+=0 .
\]
In particular $\D(\D-1)$ annihilates each of $1$, $E$ and $E_+$.
\end{lemma}

\begin{proof}
$1(x)=1$ is constant.  $E(x)=e^x$ satisfies $E'=E$.  For
$E_+(x)=e^x-1$ we have $(\D-1)E_+=e^x-(e^x-1)=1$, so
$\D(\D-1)E_+=\D(1)=0$.  Finally $\D(\D-1)1=\D(-1)=0$ and
$\D(\D-1)E=\D(0)=0$.
\end{proof}

\begin{lemma}[Convolution inheritance]
\label{lem:inherit}
For every $L$-species $A$,
\[
  (\D-1)\bigl(A\ast E\bigr)=A,
  \qquad
  \D(\D-1)\bigl(A\ast E_+\bigr)=A .
\]
\end{lemma}

\begin{proof}
Write $C=A\ast E=E\ast A$, using \cref{rem:conv-comm}.  By the Leibniz
rule~\eqref{eq:leibniz} applied with first factor $E$, and using $E(0)=1$ and
$E'=E$,
\[
  C'=E(0)A+E'\ast A=A+E\ast A=A+C,
\]
so $(\D-1)C=C'-C=A$.  Similarly put $K=A\ast E_+=E_+\ast A$.  Since
$E_+(0)=0$ and $E_+'=E$,
\[
  K'=E_+(0)A+E_+'\ast A=E\ast A,
  \qquad
  K''=E(0)A+E'\ast A=A+E\ast A=A+K',
\]
so $\D(\D-1)K=K''-K'=A$.
\end{proof}

Thus convolving with $E$ is a right inverse of $\D-1$, while convolving with
$E_+$ is a right inverse of $\D(\D-1)$.

\subsection{The normal form}

\begin{proposition}[Convolution normal form]
\label{prop:normalform}
Let $F=\Cay(1121)$.  Then
\begin{equation}
\label{eq:normalform}
  F=1+\bigl(F+F^{\bullet}\bigr)\ast E+\dpt{F}\ast E_+ .
\end{equation}
\end{proposition}

\begin{proof}
Start from~\eqref{eq:1121}.  Distributing $\odot$ over $+$ and using
$X+E_{\ge2}=E_+$ from~\eqref{eq:Edecomp},
\[
  \bigl(F+F^{\bullet}\bigr)\odot X+\bigl(F+F^{\bullet}\bigr)\odot E_{\ge2}
  =\bigl(F+F^{\bullet}\bigr)\odot\bigl(X+E_{\ge2}\bigr)
  =\bigl(F+F^{\bullet}\bigr)\odot E_+,
\]
so~\eqref{eq:1121} becomes the three-term equation~\eqref{eq:1121regrouped},
\[
  F=1+\bigl(F+F^{\bullet}\bigr)\odot E_++\dpt{F}\odot E_{\ge2}.
\]
Now turn the two ordinal products into convolutions.  By~\eqref{eq:Edecomp},
$E_+=X\odot E$ and $E_{\ge2}=X\odot E_+$, and $\odot$ is associative, so
\[
  \bigl(F+F^{\bullet}\bigr)\odot E_+
   =\bigl(F+F^{\bullet}\bigr)\odot X\odot E
   =\bigl(F+F^{\bullet}\bigr)\ast E,
  \qquad
  \dpt{F}\odot E_{\ge2}=\dpt{F}\odot X\odot E_+=\dpt{F}\ast E_+ .
\]
This is~\eqref{eq:normalform}.
\end{proof}

Every non-constant term of~\eqref{eq:normalform} is now a convolution against $E$ or $E_+$.

\subsection{One operator finishes the job}

\begin{theorem}
\label{thm:odes}
Let $F=\Cay(1121)$ and $G=\Cay(1112)$.  Then
\begin{align}
  \Bigl(1-x-\frac{x^2}{2}\Bigr)F''(x)&=(x+3)F'(x),
  &&F(0)=1,\quad F'(0)=1,
  \label{eq:ode1121}\\[2pt]
  \Bigl(1-x-\frac{x^2}{2}\Bigr)G'(x)&=2G(x)-1,
  &&G(0)=1.
  \label{eq:ode1112}
\end{align}
Each equation, together with its initial data, determines its solution uniquely
as a formal power series.
\end{theorem}

\begin{proof}
\emph{Equation~\eqref{eq:ode1121}.}  Apply $\D(\D-1)$ to
\eqref{eq:normalform}.  By \cref{lem:annihilators} the constant term $1$ dies.
By \cref{lem:inherit}, applied with $A=F+F^{\bullet}$ and then with
$A=\dpt F$,
\begin{align*}
  \D(\D-1)\Bigl(\bigl(F+F^{\bullet}\bigr)\ast E\Bigr)
   &=\D\underbrace{\Bigl((\D-1)\bigl((F+F^{\bullet})\ast E\bigr)\Bigr)}
      _{=\;F+F^{\bullet}}
   =\bigl(F+F^{\bullet}\bigr)',\\
  \D(\D-1)\Bigl(\dpt{F}\ast E_+\Bigr)&=\dpt{F}.
\end{align*}
Therefore
\begin{equation}
\label{eq:collapsed}
  \D(\D-1)F=\bigl(F+F^{\bullet}\bigr)'+\dpt{F},
\end{equation}
and both sides are now pure differential expressions in $F$.  Indeed the left
side is $F''-F'$; by~\eqref{eq:FplusFdot},
$\bigl(F+F^{\bullet}\bigr)'=(xF)''=2F'+xF''$; and by
\cref{prop:dpt-series}, $\dpt{F}=\tfrac12x^2F''+xF'$.  Thus
\[
  F''-F'=2F'+xF''+\tfrac12x^2F''+xF',
\]
and collecting the $F''$ and $F'$ terms gives
$\bigl(1-x-\tfrac{x^2}{2}\bigr)F''=(3+x)F'$, which is~\eqref{eq:ode1121}.  The
initial data are $F(0)=\lvert F[0]\rvert=1$ and $F'(0)=\lvert F[1]\rvert=1$,
read off from~\eqref{eq:1121} at $x=0$ and from its first derivative at $x=0$;
equivalently, every Cayley permutation of length $\le3$ avoids a length-four
pattern.

\emph{Equation~\eqref{eq:ode1112}.}  Multiply~\eqref{eq:1112series} by
$1-x-\tfrac{x^2}{2}=H(x)^{-1}$.

\emph{Uniqueness.}  In~\eqref{eq:ode1121}, comparing coefficients of $x^n/n!$
and writing $F'=\sum_{n\ge0}g_nx^n/n!$ gives, for $n\ge0$,
\begin{equation}
\label{eq:grec}
  g_{n+1}=(n+3)g_n+\frac{n(n+1)}{2}\,g_{n-1},
\end{equation}
which determines $g_n$ for all $n$ from $g_0=F'(0)=1$; then $F$ is determined by
$F(0)=1$.  The same computation applied to~\eqref{eq:ode1112} gives, for
$n\ge1$,
\begin{equation}
\label{eq:brec}
  2a_{n+1}-2na_n-n(n-1)a_{n-1}=4a_n,
  \qquad\text{i.e.}\qquad
  a_{n+1}=(n+2)a_n+\frac{n(n-1)}{2}a_{n-1},
\end{equation}
where $G=\sum_na_nx^n/n!$, which together with $a_0=a_1=1$ determines $G$.
(The coefficient of $a_{n-1}$ vanishes at $n=1$, so no convention for $a_{-1}$
is needed; the case $n=0$ is excluded because the constant $-1$ on the
right-hand side of~\eqref{eq:ode1112} contributes there, and indeed it is what
forces $a_1=1$ rather than $2a_0$.)  In particular no spurious solution is
introduced by having applied the second-order operator $\D(\D-1)$ in the first
part.
\end{proof}

\section{Solving the equations, and the equivalence}
\label{sec:solving}

\subsection{Solving the first-order equation}

It is convenient to name the two numbers
\begin{equation}
\label{eq:rs}
  r=\sqrt3-1,\qquad s=\sqrt3+1,
  \qquad\text{so that}\qquad
  rs=2,\quad s-r=2,\quad r+s=2\sqrt3,
\end{equation}
and to observe the factorisation
\begin{equation}
\label{eq:factor}
  1-x-\frac{x^2}{2}=\frac12\bigl(2-2x-x^2\bigr)=\frac12\bigl(3-(x+1)^2\bigr)
   =\frac12(r-x)(s+x).
\end{equation}
We also set
\begin{equation}
\label{eq:beta}
  \beta=\frac{2}{\sqrt3},
  \qquad\text{so that}\qquad
  \sqrt3\,\beta=2 .
\end{equation}

\begin{theorem}
\label{thm:1112closed}
Let $G=\Cay(1112)$.  Then
\begin{equation}
\label{eq:1112closed}
  G(x)=\frac12\left(1+\left(\frac{r\,(x+s)}{s\,(r-x)}\right)^{\!\beta}\right)
      =\frac12\left(1+\left(\frac{(2-\sqrt3)\bigl(x+1+\sqrt3\bigr)}
                                  {\sqrt3-1-x}\right)^{\!2/\sqrt3}\right).
\end{equation}
\end{theorem}

\begin{proof}
We solve the equation as an analytic germ near $x=0$; its Taylor series is the
unique formal power series solution from \cref{thm:odes}.  By
\eqref{eq:ode1112} and~\eqref{eq:factor}, separating variables,
\[
  \frac{G'}{2G-1}=\frac{1}{1-x-\frac{x^2}{2}}=\frac{2}{3-(x+1)^2}.
\]
The left side is $\frac{d}{dx}\bigl(\tfrac12\log(2G-1)\bigr)$, and
\[
  \int\frac{2\,dx}{3-(x+1)^2}
   =\frac{2}{2\sqrt3}\log\frac{\sqrt3+(x+1)}{\sqrt3-(x+1)}+\text{const}
   =\frac{1}{\sqrt3}\log\frac{x+s}{r-x}+\text{const},
\]
valid for $\lvert x\rvert$ small since $r-x>0$ and $x+s>0$ there.  Hence
\[
  \tfrac12\log\bigl(2G-1\bigr)=\frac{1}{\sqrt3}\log\frac{x+s}{r-x}+\text{const},
  \qquad\text{so}\qquad
  2G-1=K\left(\frac{x+s}{r-x}\right)^{\!\beta}
\]
for some constant $K$, with $\beta=2/\sqrt3$ as in~\eqref{eq:beta}.  Imposing
$G(0)=1$ gives $1=K(s/r)^{\beta}$, i.e.\ $K=(r/s)^{\beta}$, and
therefore~\eqref{eq:1112closed}.  For the second expression, note
\[
  \frac rs=\frac{\sqrt3-1}{\sqrt3+1}=\frac{(\sqrt3-1)^2}{(\sqrt3+1)(\sqrt3-1)}
   =\frac{4-2\sqrt3}{2}=2-\sqrt3 .
\]
\end{proof}

\subsection{Solving the second-order equation}

We also solve~\eqref{eq:ode1121} directly, without using \cref{thm:1112closed}.

\begin{proposition}
\label{prop:1121closed}
The unique formal power series solution of~\eqref{eq:ode1121} with $F(0)=1$ and
$F'(0)=1$ is the series~\eqref{eq:1112closed}.
\end{proposition}

\begin{proof}
Since $F$ itself does not appear in~\eqref{eq:ode1121}, set $\Gamma=F'$; then
\[
  \frac{\Gamma'}{\Gamma}=\frac{x+3}{1-x-\frac{x^2}{2}}=\frac{2(x+3)}{3-(x+1)^2}.
\]
Substituting $v=x+1$ and splitting,
\[
  \frac{2(v+2)}{3-v^2}=\frac{2v}{3-v^2}+\frac{4}{3-v^2},
\]
whose antiderivatives are $-\log(3-v^2)$ and
$\tfrac{4}{2\sqrt3}\log\frac{\sqrt3+v}{\sqrt3-v}
=\beta\log\frac{x+s}{r-x}$.  Since $3-v^2=(\sqrt3-v)(\sqrt3+v)=(r-x)(s+x)$
by~\eqref{eq:factor}, exponentiating gives
\[
  \Gamma(x)=K\,\frac{1}{(r-x)(s+x)}\left(\frac{x+s}{r-x}\right)^{\!\beta}
          =K\,(x+s)^{\beta-1}(r-x)^{-\beta-1}
\]
for a constant $K$.  Now
\[
  \frac{d}{dx}\left(\frac{x+s}{r-x}\right)^{\!\beta}
   =\beta\left(\frac{x+s}{r-x}\right)^{\!\beta-1}\cdot\frac{(r-x)+(x+s)}{(r-x)^2}
   =\beta(r+s)\,(x+s)^{\beta-1}(r-x)^{-\beta-1},
\]
so $\Gamma$ is a constant multiple of the derivative of
$\bigl((x+s)/(r-x)\bigr)^{\beta}$, and integrating once more,
\[
  F(x)=C_1\left(\frac{x+s}{r-x}\right)^{\!\beta}+C_2 .
\]
Imposing $F(0)=1$ and $F'(0)=1$: the second gives
$C_1\beta(r+s)s^{\beta-1}r^{-\beta-1}=1$, and since
$\beta(r+s)=\beta\cdot2\sqrt3=4$ by~\eqref{eq:beta}, this reads
$4C_1s^{\beta-1}r^{-\beta-1}=1$, i.e.
\[
  C_1=\tfrac14 r^{\beta+1}s^{1-\beta}
     =\tfrac14 (rs)\Bigl(\frac rs\Bigr)^{\beta}
     =\tfrac12\Bigl(\frac rs\Bigr)^{\beta}
\]
using $rs=2$.  Then $F(0)=C_1(s/r)^{\beta}+C_2=\tfrac12+C_2=1$ forces
$C_2=\tfrac12$, and we recover exactly~\eqref{eq:1112closed}.
\end{proof}

\subsection{The equivalence}

\begin{theorem}
\label{thm:equiv}
$\Cay(1112)=\Cay(1121)$ as $L$-species.
\end{theorem}

\begin{proof}
Let $G=\Cay(1112)$.  Differentiating~\eqref{eq:ode1112} gives
\[
  \Bigl(1-x-\frac{x^2}{2}\Bigr)G''+\bigl(-1-x\bigr)G'=2G',
  \qquad\text{i.e.}\qquad
  \Bigl(1-x-\frac{x^2}{2}\Bigr)G''=(x+3)G',
\]
which is precisely equation~\eqref{eq:ode1121}.  Moreover $G(0)=1$ by
\cref{thm:odes}, and evaluating~\eqref{eq:ode1112} at $x=0$ gives
$G'(0)=2G(0)-1=1$.  So $G$ satisfies~\eqref{eq:ode1121} with the same initial
data as $F=\Cay(1121)$.  By the uniqueness statement of \cref{thm:odes} we
conclude $F(x)=G(x)$, and by \cref{lem:Lspecies-series} this is an identity of
$L$-species.
\end{proof}

\begin{remark}
The proof above does not give an explicit bijection between $1112$- and
$1121$-avoiders.  Burstein and Mansour give a content-preserving bijective
argument at the word level following \cite[Cor.~14]{BM}; its length-three
instance was corrected in the published corrigendum.
\end{remark}

\begin{corollary}
\label{cor:eightclass}
The eight patterns
\[
  1112,\quad 1121,\quad 1211,\quad 1222,\quad 2111,\quad 2122,\quad 2212,
  \quad 2221
\]
are pairwise Cayley-equivalent, and their common counting sequence
$a_n=\lvert\Cay(1112)[n]\rvert$ satisfies $a_0=a_1=1$,
\[
  a_n=(n+1)a_{n-1}+\binom{n-1}{2}a_{n-2}\quad(n\ge2),
\]
with exponential generating series~\eqref{eq:1112closed} and first values
\[
  1,\;1,\;3,\;13,\;74,\;522,\;4394,\;42982,\;479112,\;5994616,\;83188808,
  \;1268023416,\;21059688848,\dots
\]
\end{corollary}

\begin{proof}
By \cref{ex:symclasses} the symmetry class of $1112$ is
$\{1112,1222,2111,2221\}$ and that of $1121$ is $\{1121,1211,2122,2212\}$, and
reversal and complementation preserve $\wc$.  \Cref{thm:equiv} fuses the two
classes.  The recurrence is \cref{prop:1121rec}, and the series is \cref{thm:1112closed}.
\end{proof}

\begin{remark}[The complete length-four class]
\label{rem:exactlyeight}
\Cref{cor:eightclass} proves that the eight displayed patterns are
Cayley-equivalent.  To exclude any other length-four pattern, a single differing
coefficient is enough.  Direct enumeration at $n=5$ gives $530$ avoiders for
$1111$, $522$ for our eight patterns, $520$ for the six remaining patterns with
$\max(p)=2$, $514$ for every pattern with $\max(p)=3$, and $508$ for every
pattern with $\max(p)=4$.  Hence these eight form a complete
Cayley-equivalence class among length-four patterns.  This use of finite data is
only an exclusion argument: finite agreement would not prove equivalence.
\end{remark}

\begin{remark}
\label{rem:notalgebraic}
The analytic complexity jumps between length three and length four.  The series
$\Cay(1111)(x)$ is rational by \cref{cor:1111}, whereas $\Cay(1112)(x)$ is not
even algebraic: by~\eqref{eq:1112closed} the series $2\Cay(1112)(x)-1$ is a
power of a M\"obius transformation of $x$ with the irrational exponent
$\beta=2/\sqrt3$, and an algebraic function cannot have an irrational exponent
in its Puiseux expansion at a branch point.
\end{remark}

\section{Relation to word- and max-refined equivalences}
\label{sec:wilf}

The species argument gives a new derivation and an explicit generating series,
but the equivalence of the patterns was known previously.  This section records
the precise comparison.

\subsection{Word-equivalence}

\begin{proposition}[Burstein--Mansour]
\label{prop:BM}
For $m,\ell\ge0$ with $m+\ell\ge1$, write
$v_{m,\ell}=\underbrace{1\cdots1}_{m}\,2\,\underbrace{1\cdots1}_{\ell}$.
Then all patterns $v_{m,\ell}$ with the same value of $m+\ell$ are
word-equivalent \textup{\cite[Cor.~14]{BM}}.  In particular
\[
  1112=v_{3,0},\quad 1121=v_{2,1},\quad 1211=v_{1,2},\quad 2111=v_{0,3}
\]
are word-equivalent, and hence so are their complements $2221,2212,2122,1222$.
\end{proposition}

The proof of \cite[Thm.~13]{BM} also tracks the number and placement of the
smallest letter in a $v_{m,\ell}$-avoiding word.  For $v_{2,1}=1121$, its
restriction specializes to the consecutive-block condition on the $1$'s used
in \cref{lem:shape}.  Thus the underlying shape phenomenon is already present
at the word level; \cref{sec:1121} packages the required gap data as an
$L$-species construction.

Jel\'inek and Mansour~\cite{JM} determine all word-equivalence classes of
patterns of length at most six, and \cite[Table~1]{JM} also lists
$1112\ww1121$.

\begin{corollary}
\label{cor:known}
By the literature alone, the eight patterns in \cref{cor:eightclass} are
Cayley-max-equivalent and hence Cayley-equivalent.
\end{corollary}

\begin{proof}
By \cref{prop:BM} they are pairwise word-equivalent.  By
\cite[Prop.~8.3]{CCEG}, $p\ww q$ if and only if $p\wcm q$; the proof there is
the binomial inversion
\[
  \lvert[k]^n(p)\rvert=\sum_{i=0}^{k}\binom ki\lvert\Cay_i(p)[n]\rvert,
  \qquad
  \lvert\Cay_k(p)[n]\rvert=\sum_{i=0}^{k}(-1)^{k-i}\binom ki
    \lvert[i]^n(p)\rvert.
\]
Finally $\wcm$ implies $\wc$ by summing over $k$.
\end{proof}

\subsection{What the species argument adds}

Because equality of generating series is equivalent to isomorphism for
$L$-species (\cref{lem:Lspecies-series}), \cref{thm:equiv} is not a stronger
equivalence statement than \cref{cor:known}.  The difference is the route to
the result.  Burstein and Mansour already give a structural analysis of
$v_{m,\ell}$-avoiding words; here the two-gap data for $1121$ is encoded by
$\dpt F$, leading to the species equations~\eqref{eq:1121} and
\eqref{eq:1112}.  The convolution calculation then turns those equations into
the differential equations of \cref{thm:odes}.

The same calculation also gives the explicit Cayley exponential generating
series \eqref{eq:1112closed}.  The word-equivalence results of \cite{BM,JM}
do not state this series.  One could in principle recover Cayley counts from
word counts using the inversion in \cite[Lem.~8.2]{CCEG}, but we have not found
this carried out in the literature.

\subsection{Computational checks}
\label{ssec:evidence}

The computations in this report are checks, not proofs of the equivalence.
Direct enumeration of Cayley permutations through length eight agrees with the
coefficients obtained from the recurrences, and direct word counts for
$k\le4$ and $n\le12$ agree with \cref{prop:BM}.  The Cayley permutations were
generated recursively as ballots; the word counts used a memoized search that
tracks partial occurrences of the forbidden pattern.

For the complete-class statement in \cref{rem:exactlyeight}, the logic is
different: a single differing coefficient proves inequivalence.  The counts at
$n=5$ already separate the eight patterns from every other length-four pattern.
Finite agreement alone would not establish an equivalence.

\section{Open problems}
\label{sec:open}

\subsection{Species and the finer equivalences}

The species framework computes $\Cay(p)(x)$, and hence decides $\wc$.  As used
here it is blind to $\wcm$, since the exponential generating series records only
$\lvert\Cay(p)[n]\rvert$ and forgets $\max(w)$.  Since $\wcm$ is the equivalence
matching word-equivalence \cite[Prop.~8.3]{CCEG}, and several of the conjectures
\cite[Conj.~8.5--8.8]{CCEG} concern the refined relations, this is a real
limitation.

\begin{question}
\label{q:refined}
Is there a refinement of the species approach that computes
$\lvert\Cay_k(p)[n]\rvert$, and hence decides Cayley-max-equivalence directly?
\end{question}

There is a concrete reason to hope so.  Under the ballot correspondence
$\max(w)$ is the number of blocks, so one is asking to refine $\Bal=L(E_+)$ to
$1/(1-uE_+)$, working with $\sum_{n,k}\lvert\Cay_k(p)[n]\rvert u^kx^n/n!$.  All
the operations used here ($+$, $\cdot$, $\odot$, $\ast$, $\D$, pointing and
$\dpt{\cdot}$) act on the position set and not on the letters, so each plausibly
lifts.  The step needing care is the reduction of \cref{def:reduction}, which
decreases $\max(w)$ by exactly one --- encouraging, since it suggests the
refinement of~\eqref{eq:1121} would carry a factor of $u$ on every term coming
from an insertion.  We have not carried this out.

\subsection{The remaining patterns with \texorpdfstring{$\max(p)=2$}{max(p)=2}}

Among the length-four patterns with $\max(p)\le2$ there are six symmetry
classes, represented by $1111$, $1112$, $1121$, $1122$, $1221$ and $1212$.  This
report determines the first three: the singleton $\{1111\}$ in \cref{sec:1111},
and the classes of $1112$ and $1121$ --- fused by \cref{thm:equiv} --- in
\cref{cor:eightclass}.  The three that remain are precisely the patterns with
two $1$'s and two $2$'s.

\begin{problem}
\label{prob:22}
Determine $\Cay(1122)$, $\Cay(1221)$ and $\Cay(1212)$.
\end{problem}

The method of \cref{sec:1121} does not apply.  Its engine is \cref{lem:shape},
which constrains the positions of the letter $1$ to a rigid shape
\emph{independently of the reduced word}; that rigidity is available because
$1121$ has the form $v_{m,\ell}$ of \cref{prop:BM}, a single $2$ among a run of
$1$'s, so deleting the $1$'s leaves a condition on the $1$'s alone, expressible
by boundedly many gaps.  For $1122$, $1212$ and $1221$ no letter occurs exactly
once.  Deleting the $1$'s from a $1212$-avoider leaves a constraint coupling the
positions of the $1$'s to the internal structure of the reduced word ---
specifically to which pairs of its positions carry equal letters, since an
occurrence of $1212$ with repeated smaller letter $1$ needs a pair $j<l$ with
$v_j=v_l$, a $1$ before $j$ and a further $1$ strictly between $j$ and $l$ ---
and that is not a statement about boundedly many gaps.  Solving \cref{prob:22}
should therefore require either a different decomposition or an operation
recording unboundedly much data.

One special case is worth isolating.  Recall from~\cite[\S7]{CCEG} that a Cayley
permutation is \emph{primitive} if it is nonempty with no flat step
($w_i\ne w_{i+1}$ for all $i$), that $\Prim$ is the $L$-species of primitive
Cayley permutations, and that if $p$ is itself primitive then
\begin{equation}
\label{eq:primtransfer}
  \Cay(p)=1+\int\bigl(E\cdot\Prim(p)'\bigr),
  \qquad
  \Prim(p)=\int\bigl(E^{-1}\cdot\Cay(p)'\bigr)
\end{equation}
\cite[Prop.~7.3]{CCEG}.  Of the six symmetry classes above exactly one is
primitive: $1212$ is, while $1111$, $1112$, $1121$, $1122$ and $1221$ all have a
flat step.  So~\eqref{eq:primtransfer} applies to $1212$ and to none of the
others.

\begin{problem}
\label{prob:1212}
Determine $\Prim(1212)$ and deduce $\Cay(1212)$ via~\eqref{eq:primtransfer}.
\end{problem}

Primitive $1212$-avoiders may be easier to decompose than general ones, since
forbidding flat steps removes the interaction between repeated letters that
obstructs the general case.  That is speculation, but speculation with a precise
target: by~\eqref{eq:primtransfer} the two problems are equivalent, so
\cref{prob:1212} is a reformulation of one third of \cref{prob:22} and not a
detour.  In the other direction, the primitivity hypothesis
in~\cite[Prop.~7.3]{CCEG} is essential --- duplicating letters of a
$\Prim(p)'$-structure can create an occurrence of a non-primitive $p$ --- so
nothing in this report determines $\lvert\Prim(1111)[n]\rvert$,
$\lvert\Prim(1112)[n]\rvert$ or $\lvert\Prim(1121)[n]\rvert$.  Whether a correct
analogue of~\eqref{eq:primtransfer} exists for non-primitive $p$ seems to us
interesting in its own right.

\subsection{Patterns with larger maximum letter}

\begin{problem}
\label{prob:max34}
Determine the generating series $\Cay(p)(x)$ for the length-four patterns $p$
with $\max(p)=3$ and with $\max(p)=4$.
\end{problem}

For $\max(p)=4$ the patterns are exactly the $24$ permutations in $S_4$, and the
classical comparison is discouraging: there are three Wilf classes of
length-four permutation patterns, and the generating function for
$1324$-avoiding permutations is famously not known in closed form.  Even at
length three \cite[\S7]{CCEG} could not solve their equation for $\Cay(231)$ and
fell back on \cite{ChenDaiZhou,Kasraoui} for the ordinary generating series.  So
this half of \cref{prob:max34} is probably out of reach of the present methods.

The case $\max(p)=3$ looks more tractable, and the eight patterns
\[
  1123,\ 1132,\ 1233,\ 2133,\ 2311,\ 3211,\ 3312,\ 3321
\]
are a natural first target.  Exactly as for our eight-element class, they form
the union of the two disjoint symmetry classes of $1123$ and of $1132$, and
direct enumeration gives them the common counting sequence
\[
  1,\;1,\;3,\;13,\;74,\;514,\;4170,\;38484
\]
for $n\le7$, together with equal word counts $\lvert[k]^n(p)\rvert$ for $k\le4$
and $n\le10$.  In fact their Cayley-equivalence is already a theorem:
\cite[Table~1]{JM} records $1123\ww1132$, and since $\ww$ is preserved by
reversal and complementation this makes all eight patterns word-equivalent,
hence Cayley-max-equivalent and Cayley-equivalent by
\cite[Prop.~8.3]{CCEG}.  What is missing is exactly what \cref{sec:1121,sec:1112,sec:normalform,sec:solving} supply for our own eight patterns: species
equations, a structural proof of the fusion, and the generating series.  An
$L$-species proof in the style of \cref{thm:equiv} would be a direct
generalisation of the present work.

\subsection{Longer patterns}

\begin{problem}
\label{prob:longer}
For $m,\ell\ge0$ with $m+\ell\ge1$, does the family
$F^{\langle t\rangle}[\ell]=F[\ell]\times\MSet_t(\ell)$, with
$\lvert F^{\langle t\rangle}[r]\rvert=\binom{r+t-1}{t}\lvert F[r]\rvert$ and
generating series a $\Rat$-linear combination of the $x^jF^{(j)}$ with
$j\le t$, suffice to express the recursive structure of
$\Cay(1^{m}\,2\,1^{\,\ell})$?
\end{problem}

The proof of \cite[Thm.~13]{BM} gives the corresponding restriction on the
smallest letter for general $v_{m,\ell}$: its copies are confined to boundedly
many gaps, with a consecutive block forced once enough copies occur.  For
$m+\ell=3$, the $v_{2,1}=1121$ case is the condition used in
\cref{lem:shape}.  This suggests replacing $\MSet_2$ by
$\MSet_{m+\ell-1}$ in a uniform species formulation.  If the resulting species
equations admit a convolution form similar to \cref{sec:normalform}, they may
also lead to explicit generating series for this family.

\section*{Acknowledgements}
\addcontentsline{toc}{section}{Acknowledgements}

This work was carried out in the Summer Research Experience for Undergraduates
(REU) of the Harvard University Department of Mathematics.  I thank my adviser,
Philip Matchett Wood, for suggesting this circle of problems and for his
guidance throughout, and Wes Cain, who generously supervised my progress for
several weeks when my adviser was unavailable.  I am grateful to my fellow REU
participants for many useful conversations and for their comments on early
versions of the talk from which \cref{sec:1121} grew.  Financial support was
provided by the Harvard Department of Mathematics, the Center of
Mathematical Sciences and Applications (CMSA), and the Harvard College Research Program (HCRP).

\end{document}